\documentclass[11pt,a4paper]{article}
\usepackage[T1]{fontenc}
\usepackage{lmodern,amsmath,amssymb,amsthm,booktabs,array}
\usepackage[margin=25mm]{geometry}
\usepackage[hidelinks]{hyperref}
\hypersetup{pdftitle={The cyclic diagnosability of (n,k)-star graphs under the PMC and MM* models},pdfsubject={Graph theory; cyclic diagnosability}}

\usepackage{indentfirst}
\usepackage[hidelinks]{hyperref}
\newtheorem{theorem}{Theorem}
\newtheorem{lemma}[theorem]{Lemma}

\theoremstyle{definition}

\theoremstyle{remark}

  {\list{}{\leftmargin=#1\rightmargin=#1}\item[]}%
  {\endlist}

\usepackage{tikz}
\usetikzlibrary{arrows.meta}
\usetikzlibrary{matrix}
\usepackage{graphicx}
\usepackage{caption}

\definecolor{safeFill}{HTML}{E4F2EE}
\definecolor{aFill}{HTML}{DAE8F6}
\definecolor{bFill}{HTML}{F7E7D8}
\definecolor{edgeInk}{HTML}{273B4B}

\tikzset{
  vertex/.style={
    circle,
    draw=edgeInk,
    line width=.8pt,
    minimum size=8.8mm,
    inner sep=0pt,
    font=\small
  },
  safe/.style={vertex,fill=safeFill},
  onlyA/.style={vertex,fill=aFill},
  onlyB/.style={vertex,fill=bFill},
  test/.style={
    -{Stealth[length=2.7mm,width=1.9mm]},
    line width=1.2pt,
    draw=edgeInk
  },
  comparison/.style={
    line width=1.2pt,
    draw=edgeInk
  },
  panel/.style={
    rounded corners=2.5pt,
    draw=black!25,
    line width=.55pt
  },
  key/.style={
    font=\scriptsize,
    text=edgeInk
  }
}

\usepackage{lmodern}
\newif\ifMonochrome
\Monochromefalse 
\newif\ifShowLegend
\ShowLegendtrue
\newif\ifShowName
\ShowNametrue

\newcommand{\ct}{\operatorname{ct}}
\newcommand{\PMC}{\mathrm{PMC}}
\newcommand{\MM}{\mathrm{MM}^{*}}
\newcommand{\Mod}{\mathcal M}
\newcommand{\Sn}{S_{n,k}}
\newcommand{\T}{t_0}
\usepackage{enumitem}
\setlist[enumerate,1]{
    label=\textup{(\arabic*)},
    ref=\arabic*,
    labelindent=1.5em,
    leftmargin=*,
    labelsep=0.5em,
    itemsep=3pt,
    parsep=0pt,
    topsep=5pt
}
\allowdisplaybreaks[2]
\title{Exact cyclic diagnosability of $(n,k)$-star graphs
under the PMC and MM$^{*}$ models}
\author{{\small Ansong Ma$^{1}$,~~Rong-Xia Hao$^{1,}$\footnote{Corresponding author E-mail address: rxhao@bjtu.edu.cn.}\;,~~
Jianbing Liu$^{1}$,
~~Jou-Ming Chang$^{2}$,
~~Eddie Cheng$^{3}$}\\\\
{\small $^1$~School of Mathematics and Statistics, Beijing Jiaotong University, Beijing 100044, China}\\
{\small $^2$~Institute of Information and Decision Sciences, National Taipei University of Business,} \\
{\small Taipei 10051, Taiwan}\\
{\small $^3$~Department of Mathematics and Statistics, Oakland University, Rochester, MI 48309, USA}\\
}
\date{}
\begin{document}
\maketitle
\vspace{-2em}
\begin{abstract}

A set $F$ of vertices of a graph $G$ is a cyclic fault set if at least two components of $G-F$ contain cycles. The cyclic diagnosability of $G$, denoted by $\ct_{\Mod}(G)$, is the largest integer $t$ such that any two distinct cyclic fault sets of size at most $t$ are distinguishable under a given diagnosis model $\Mod$. Shangguan et al.\ [Discrete Appl.\ Math.\ 378 (2026), 727--739] studied the cyclic diagnosability of the $(n,k)$-star graph $\Sn$ under the model $\Mod\in\{\PMC, \MM\}$, showing that $n+3k-7\leq\ct_{\Mod}(G)\leq2n+2k-7$ for $k\geq 3$ and $n-k\geq 4$. In this paper, we determine the exact cyclic diagnosability of the $(n,k)$-star graphs. Specifically, we prove that $\ct_{\PMC}(\Sn)=\ct_{\MM}(\Sn)=\min\{2n+2k-7,\ n+5k-9\}$ for $n$ and $k$ in the same range as before.
\end{abstract}
\noindent\textbf{Keywords:} $(n,k)$-star graphs; cyclic diagnosability; PMC model; MM$^{*}$ model
\vspace{0.2cm}

\noindent\textbf{MSC 2020:} 05C40, 68M15
\vspace{0.2cm}

\section{Introduction}
An interconnection network can be modeled as a graph $G=(V,E)$,
in which the vertices represent processors and edges represent
communication links between processors.
The diagnosability of a network measures its ability to
identify faulty processors from test results. Two common diagnosis models are the PMC model~\cite{Preparata} and the MM$^{*}$ model~\cite{Sengupta}.
Under the PMC model, each processor tests its neighbors.
Under the MM$^{*}$ model, each processor compares the
responses of every pair of its neighbors.

Classical diagnosability does not consider the structure of the remaining graph after the faulty vertices are deleted.
Several forms of diagnosability have been introduced to study fault sets with additional restrictions, such as $g$-good-neighbor conditional diagnosability~\cite{Peng2012} and $g$-extra conditional diagnosability~\cite{ZhangYang2016}.
The relationship between connectivity and diagnosability
has also received considerable attention.
Lin et al.~\cite{Lin2018} established a
relationship between the $3$-extra connectivity and the
conditional diagnosability of regular graphs under
the PMC model.

Cyclic diagnosability imposes a different restriction on fault sets. Specifically, after the fault set is deleted, the remaining graph contains at least two connected components with cycles.
A set $F\subseteq V(G)$ is called a \emph{cyclic fault set}
if at least two components of $G-F$ contain cycles.
Under a diagnosis model $\Mod$, the \emph{cyclic
diagnosability} of $G$, denoted by $\ct_{\Mod}(G)$,
is the largest integer $t$ such that any two distinct
cyclic fault sets of size at most $t$ are distinguishable.
Zhang et al.~\cite{Zhang2024} studied the cyclic
diagnosability of hypercubes under the PMC and MM$^{*}$
models.
They also investigated the relationship between cyclic
connectivity and cyclic diagnosability in regular
networks~\cite{ZhangEtAl2024}.
Recently, Liu et al.~\cite{Liu2025} determined the cyclic
diagnosability of star graphs under both models.

The star graph is a well-known model for interconnection
networks~\cite{Akers1989}.
As a generalization of the star graph, the $(n,k)$-star
graph $\Sn$ was introduced by Chiang and
Chen~\cite{Chiang1995}.
They further studied its topological properties
in~\cite{Chiang1998}.
The graph $\Sn$ is $(n-1)$-regular and can be decomposed
into $n$ vertex-disjoint copies of $S_{n-1,k-1}$.
Yuan et al.~\cite{Yuan2011} studied the structure of
$(n,k)$-star graphs after the deletion of a linear
number of vertices.
 
Several results are known on the diagnosability
of $(n,k)$-star graphs.
Chang and Hsieh~\cite{Chang2018} studied their conditional diagnosability under the PMC model, while Chang et al.~\cite{Chang2015} addressed the same problem using the comparison diagnosis model. Lv et al.~\cite{Lv} determined the $g$-extra connectivity and examined the $g$-extra conditional diagnosability of $(n,k)$-star graphs. They also obtained a bound on the number of vertices
outside the largest component after vertex deletion.
More recently, Wang et al.~\cite{Wang} further studied the component reliability of these graphs. For cyclic diagnosability, Guo et al.~\cite{Guo2026}
studied $(n,k)$-bubble-sort networks and $(n,k)$-star
networks.
Shangguan et al.~\cite{Shangguan} obtained the following
lower and upper bounds on the cyclic diagnosability
of $(n,k)$-star graphs under the PMC and MM$^{*}$ models.
For $k\geq 3$ and $n-k\geq 4$, they proved that
\[
  n+3k-7\leq \ct_{\Mod}(\Sn)\leq 2n+2k-7,
  \qquad \Mod\in\{\PMC,\MM\}.
\]

In this paper, we determine the exact cyclic diagnosability of $(n,k)$-star graphs for $k\geq 3$ and $n-k\geq 4$. Our main result is as follows.


\begin{theorem}\label{thm:main}
Let $k\geq 3$ and $n-k\geq 4$. Then
\[
  \ct_{\PMC}(\Sn)=\ct_{\MM}(\Sn)
  =\min\{2n+2k-7,\ n+5k-9\}.
\]
\end{theorem}



The rest of this paper is organized as follows.
In Section~2, we introduce basic notation and terminology,
recall the PMC and MM$^{*}$ models, and review properties of $(n,k)$-star graphs.
In Section~3, we establish several neighborhood bounds and analyze the structure of $(n,k)$-star graphs after vertex deletion.
In Section~4, we present two constructions to derive upper bounds on the cyclic diagnosability of $(n,k)$-star graphs. We then give a sufficient condition for a regular graph to be cyclic $t$-diagnosable under both models and apply it to obtain a lower bound.
This completes the proof of Theorem~\ref{thm:main}.
Finally, Section~5 concludes the paper.


\section{Preliminaries}

All graphs considered in this paper are finite, simple,
and undirected.
For a graph $G$, let $V(G)$ and $E(G)$ denote its
vertex set and edge set, respectively.
For a vertex $u\in V(G)$, let $N_G(u)$ denote the set
of neighbors of $u$ in $G$, and let
$d_G(u)=|N_G(u)|$ be its degree.
A graph is \emph{$r$-regular} if every vertex has degree $r$.
For two distinct vertices $u,v\in V(G)$, the vertices
in $N_G(u)\cap N_G(v)$ are their
common neighbors.

For a subset $X\subseteq V(G)$, let $G[X]$ denote the
\emph{induced subgraph} of $G$ on $X$, and let
$G-X=G[V(G)\setminus X]$. 
The \emph{open neighborhood} of $X$ in $G$ is defined by
\[
  N_G(X)=\{v\in V(G)\setminus X:
  N_G(v)\cap X\neq\varnothing\}.
\]
The \emph{closed neighborhood} of $X$ in $G$ is
$N_G[X]=N_G(X)\cup X$.
For a subgraph $H$ of $G$, we denote
$N_G(H)=N_G(V(H))$ and $N_G[H]=N_G[V(H)]$.
We omit the subscript $G$ when the graph is clear.

For a positive integer $r$, a graph $G$ is \emph{$r$-connected} if $|V(G)|\geq r+1$
and $G-X$ is connected for every $X\subseteq V(G)$
with $|X|<r$.
A graph is \emph{$r$-edge-connected} if it remains
connected after deleting any set of fewer
than $r$ edges.
A \emph{matching} in a graph is a set of pairwise
vertex-disjoint edges.
For two vertex sets $F_1,F_2\subseteq V(G)$, their
\emph{symmetric difference} is defined by
$F_1\triangle F_2=(F_1\setminus F_2)\cup(F_2\setminus F_1)$.
For a positive integer $m$, let $[m]=\{1,2,\ldots,m\}$,
and let $K_m$ denote the \emph{complete graph}
on $m$ vertices.
For $m\geq 3$, let $C_m$ denote the cycle
of length $m$. For notational convenience, 
we write $G\cong H$ to mean that two graphs $G$ and $H$ are \emph{isomorphic}. 
Also, denote $|G|=|V(G)|$, and $H\subseteq G$ if $H=G[X]$ for some $X\subseteq V(G)$.




We first recall the PMC and MM$^{*}$ diagnosis models.
Let $G$ be a graph, and let
$F\subseteq V(G)$ be a fault set.
Under the PMC model~\cite{Preparata}, each vertex can test each of
its neighbors. 
Suppose that $u$ tests a vertex $v\in N_G(u)$.
If $u\notin F$, the test result is $0$ when $v\notin F$
and $1$ when $v\in F$. If $u\in F$, either outcome is possible.
Under the MM$^*$ model~\cite{Sengupta}, each
vertex $u$ compares every pair of its distinct neighbors. Suppose that $u$ compares two neighbors $v$ and $w$.
If $u\notin F$, the outcome is $0$
when both $v$ and $w$ lie outside $F$,
and $1$ when at least one of them
belongs to $F$.
If $u\in F$, the outcome may be
either $0$ or $1$.


A \emph{syndrome} is the collection of outcomes from all
tests or comparisons under a given diagnosis model.
A syndrome is \emph{compatible} with a fault set $F$
if it can be obtained when precisely the vertices in $F$
are faulty.
For $\Mod\in\{\PMC,\MM\}$, let $\Sigma_{\Mod}(F)$ denote
the set of all syndromes compatible with $F$ under
the model $\Mod$.
Let $F_1, F_2\subseteq V(G)$ be two distinct fault sets.
We say that $F_1$ and $F_2$ are \emph{distinguishable}
under $\Mod$ if $\Sigma_{\Mod}(F_1)\cap\Sigma_{\Mod}(F_2)=\varnothing$.
Otherwise, they are \emph{indistinguishable} under $\Mod$.
The graph $G$ is \emph{cyclic $t$-diagnosable} under $\Mod$ if any two distinct cyclic fault sets $F_1,F_2$ with $|F_1|,|F_2|\leq t$ are distinguishable under this model.
Recall that the largest such integer $t$ is called the cyclic diagnosability of $G$ under $\Mod$, denoted by $\ct_{\Mod}(G)$.



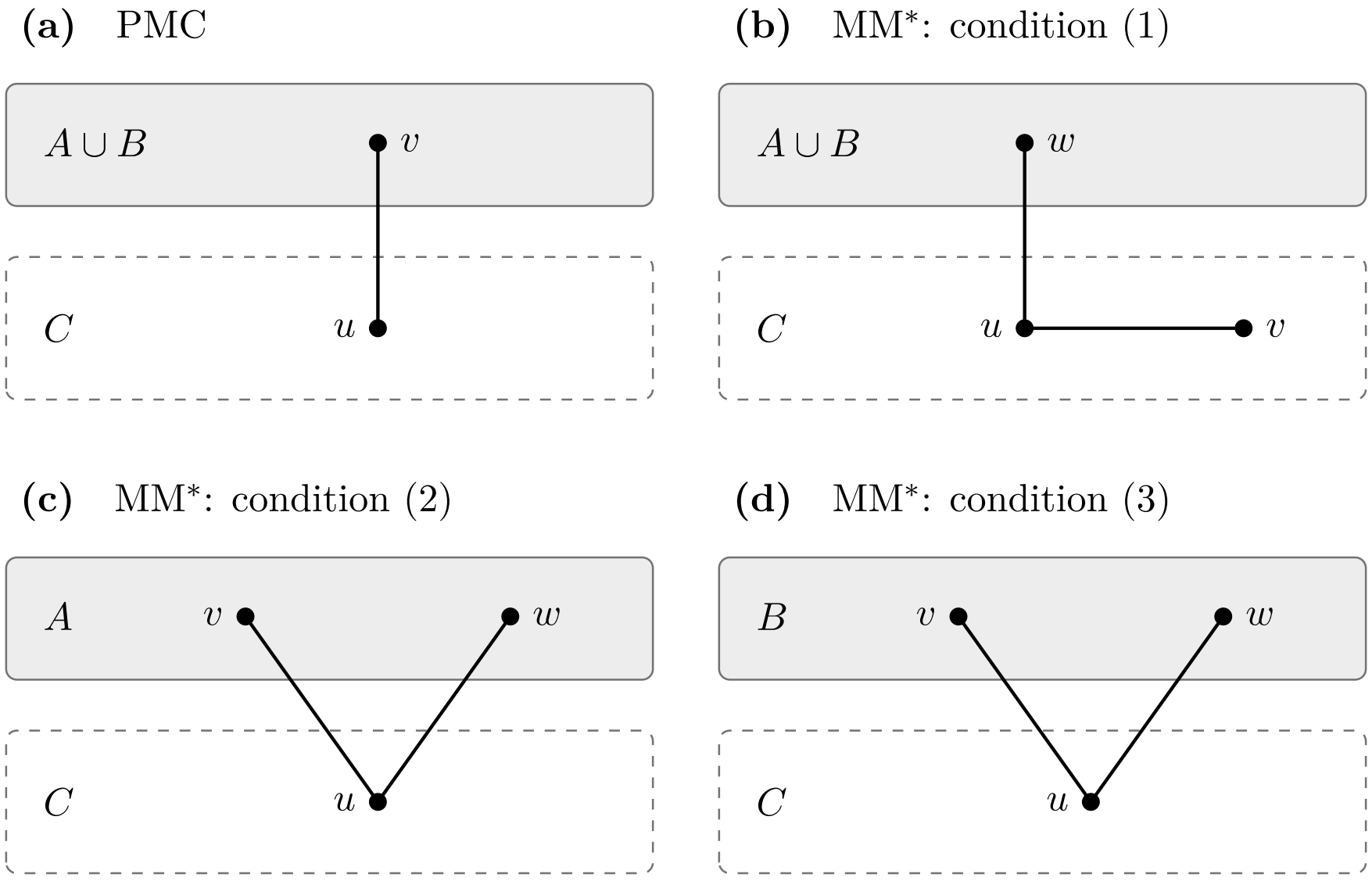
\begin{figure}[htbp]
    \centering
    \resizebox{0.72\linewidth}{!}{%
    \begin{tikzpicture}[
        x=1cm,
        y=1cm,
        font=\normalsize,
        region/.style={
            draw=black!55,
            line width=0.55pt,
            rounded corners=3pt
        },
        upper/.style={
            region,
            fill=black!7
        },
        lower/.style={
            region,
            dashed,
            fill=white
        },
        vertex/.style={
            circle,
            fill=black,
            draw=black,
            inner sep=0pt,
            minimum size=4.6pt
        },
        tester/.style={
            rectangle,
            draw=black,
            fill=white,
            line width=0.85pt,
            inner sep=0pt,
            minimum size=6.3pt
        },
        edge/.style={
            draw=black,
            line width=0.95pt
        },
        setlabel/.style={
            anchor=west,
            font=\normalsize
        },
        paneltitle/.style={
            anchor=west,
            font=\normalsize
        },
        vlabel/.style={
            font=\normalsize,
            inner sep=3pt
        }
    ]

    \begin{scope}
        \node[paneltitle] at (0,4.2)
            {\textbf{(a)}\quad PMC};

        \draw[upper] (0,2.45) rectangle (6.35,3.65);
        \draw[lower] (0,0.55) rectangle (6.35,1.95);

        \node[setlabel] at (0.23,3.07) {$A\cup B$};
        \node[setlabel] at (0.23,1.25) {$C$};

        \coordinate (au) at (3.65,1.25);
        \coordinate (av) at (3.65,3.07);

        \draw[edge] (au) -- (av);

        \node[vertex] at (au) {};
        \node[vertex] at (av) {};

        \node[vlabel,left=3pt] at (au) {$u$};
        \node[vlabel,right=3pt] at (av) {$v$};
    \end{scope}

    \begin{scope}[xshift=7cm]
        \node[paneltitle] at (0,4.2)
            {\textbf{(b)}\quad MM$^{*}$: condition (1)};

        \draw[upper] (0,2.45) rectangle (6.35,3.65);
        \draw[lower] (0,0.55) rectangle (6.35,1.95);

        \node[setlabel] at (0.23,3.07) {$A\cup B$};
        \node[setlabel] at (0.23,1.25) {$C$};

        \coordinate (bu) at (3,1.25);
        \coordinate (bv) at (5.15,1.25);
        \coordinate (bw) at (3,3.07);

        \draw[edge] (bv) -- (bu) -- (bw);

        \node[vertex] at (bu) {};
        \node[vertex] at (bv) {};
        \node[vertex] at (bw) {};

        \node[vlabel,left=3pt] at (bu) {$u$};
        \node[vlabel,right=3pt] at (bv) {$v$};
        \node[vlabel,right=3pt] at (bw) {$w$};
    \end{scope}

    \begin{scope}[yshift=-4.65cm]
        \node[paneltitle] at (0,4.2)
            {\textbf{(c)}\quad MM$^{*}$: condition (2)};

        \draw[upper] (0,2.45) rectangle (6.35,3.65);
        \draw[lower] (0,0.55) rectangle (6.35,1.95);

        \node[setlabel] at (0.23,3.07) {$A$};
        \node[setlabel] at (0.23,1.25) {$C$};

        \coordinate (cu) at (3.65,1.25);
        \coordinate (cv) at (2.35,3.07);
        \coordinate (cw) at (4.95,3.07);

        \draw[edge] (cv) -- (cu) -- (cw);

        \node[vertex] at (cu) {};
        \node[vertex] at (cv) {};
        \node[vertex] at (cw) {};

        \node[vlabel,left=3pt] at (cu) {$u$};
        \node[vlabel,left=3pt] at (cv) {$v$};
        \node[vlabel,right=3pt] at (cw) {$w$};
    \end{scope}

    \begin{scope}[xshift=7cm,yshift=-4.65cm]
        \node[paneltitle] at (0,4.2)
            {\textbf{(d)}\quad MM$^{*}$: condition (3)};

        \draw[upper] (0,2.45) rectangle (6.35,3.65);
        \draw[lower] (0,0.55) rectangle (6.35,1.95);

        \node[setlabel] at (0.23,3.07) {$B$};
        \node[setlabel] at (0.23,1.25) {$C$};

        \coordinate (du) at (3.65,1.25);
        \coordinate (dv) at (2.35,3.07);
        \coordinate (dw) at (4.95,3.07);

        \draw[edge] (dv) -- (du) -- (dw);

        \node[vertex] at (du) {};
        \node[vertex] at (dv) {};
        \node[vertex] at (dw) {};

        \node[vlabel,left=3pt] at (du) {$u$};
        \node[vlabel,left=3pt] at (dv) {$v$};
        \node[vlabel,right=3pt] at (dw) {$w$};
    \end{scope}


    \end{tikzpicture}%
    }

        \caption{Distinguishability under the PMC and MM$^{*}$ models.}
    \label{fig:distinguishable-models}
\end{figure}

Let $F_1,F_2\subseteq V(G)$ be two distinct fault sets, and let
$A=F_1\setminus F_2$, $B=F_2\setminus F_1$, and
$C=V(G)\setminus(F_1\cup F_2)$.
The following lemmas give the conditions for $F_1$ and $F_2$
to be distinguishable under the PMC and MM$^{*}$ models.
\begin{lemma}[\cite{Lv,Preparata}]\label{lem:pmc}
The fault sets $F_1$ and $F_2$ are distinguishable under the PMC model if and only if there is an edge joining $C$ to $A\cup B$ (see Fig.~\ref{fig:distinguishable-models}(a)).
\end{lemma}
\begin{lemma}[\cite{Lv,Sengupta}]\label{lem:mm}
The fault sets $F_1$ and $F_2$ are distinguishable under the MM$^{*}$ model if and only if some vertex $u\in C$ satisfies at least one of the following conditions:
\begin{enumerate}
\item $u$ has a neighbor in $C$ and a neighbor in $A\cup B$(see Fig.~\ref{fig:distinguishable-models}(b));
\item $u$ has at least two neighbors in $A$ (see Fig.~\ref{fig:distinguishable-models}(c));
\item $u$ has at least two neighbors in $B$ (see Fig.~\ref{fig:distinguishable-models}(d)).
\end{enumerate}
\end{lemma}

By Lemma~\ref{lem:mm}, two fault sets $F_1$ and $F_2$ are indistinguishable
under the MM$^{*}$ model if and only if every vertex $u\in C$
satisfies $|N_G(u)\cap A|\leq 1$, $|N_G(u)\cap B|\leq 1$,
and no vertex of $C$ has both a neighbor in $C$ and a neighbor in $A\cup B$.
Moreover, if $F_1$ and $F_2$ are indistinguishable under the MM$^{*}$ model, then for every $u\in C$, $N_G(u)\cap C\neq\varnothing$ implies $N_G(u)\cap(A\cup B)=\varnothing$.




Consider two distinct fault sets $F_1$ and $F_2$ that are distinguishable under the MM\(^{*}\) model. By Lemma~\ref{lem:mm}, there exists an edge between $C$ and $A\cup B$. Hence, by Lemma~\ref{lem:pmc}, $F_1$ and $F_2$ are also distinguishable under the PMC model. This implies that
\begin{equation}\label{eq:model-order}
\ct_{\MM}(G) \leq \ct_{\PMC}(G).
\end{equation}
Therefore, to prove that
$\ct_{\MM}(G)=\ct_{\PMC}(G)=t$, it suffices to show
that $G$ is cyclic $t$-diagnosable under the MM$^{*}$
model and to construct two distinct cyclic fault sets
$F_1$ and $F_2$ that are indistinguishable under the
PMC model, with $\max\{|F_1|,|F_2|\}=t+1$.
\medskip

We next recall the definition and basic properties
of the \emph{$(n,k)$-star graph} $\Sn$,
a generalization of the star graph $S_n$ obtained by setting $k=n-1$.
Let $n$ and $k$ be positive integers with $1\leq k\leq n$.
The vertex set of $\Sn$ consists of all ordered $k$-tuples
$(p_1,p_2,\ldots,p_k)$ of distinct elements from $[n]$.
Hence, $|V(\Sn)|=n!/(n-k)!$.
Two vertices of $\Sn$ are adjacent if and only if one of the following operations applies:
\begin{enumerate}
    \item[(1)] Exchange the first symbol with any one of
    the remaining $k-1$ symbols.
    \item[(2)] Replace the first symbol with a symbol
    from $[n]$ that does not occur in the $k$-tuple.
\end{enumerate}
The edges obtained by operations (1) and (2) are called
\emph{swap edges} and \emph{$1$-edges}, respectively.
Two vertices joined by a swap edge are called
\emph{swap neighbors}.

\begin{figure}[htb]
    \centering
    \resizebox{0.75\linewidth}{!}{
\begin{tikzpicture}[x=1.06cm,y=1.06cm,line cap=round,line join=round]
  \ifMonochrome
    \colorlet{SInk}{black!95}
    \colorlet{SWash}{black!5}
    \colorlet{SBlue}{black!94}
    \colorlet{SCopper}{black!78}
    \def\ReplaceWidth{2.05pt}
    \def\OuterWidth{.78pt}
  \else
    \definecolor{SInk}{HTML}{162C42}
    \definecolor{SWash}{HTML}{EDF5F8}
    \definecolor{SBlue}{HTML}{005DE0}
    \definecolor{SCopper}{HTML}{B65325}
    \def\ReplaceWidth{1.76pt}
    \def\OuterWidth{.96pt}
  \fi
  \tikzset{
    replaceEdge/.style={draw=SInk,line width=\ReplaceWidth},
    swapTwo/.style={draw=SBlue,line width=1.65pt,line cap=round,
                    dash pattern=on 0pt off 2.76pt},
    swapThree/.style={draw=SCopper,line width=\OuterWidth},
    bridge/.style={preaction={draw=white,solid,line width=2.97pt}},
    numberedVertex/.style={circle,draw=SInk,fill=white,text=SInk,
      minimum size=23.4pt,inner sep=0pt,line width=.88pt,
      font=\sffamily\bfseries\fontsize{10.5}{10.5}\selectfont},
    keyText/.style={text=SInk,font=\fontsize{15}{16}\selectfont,inner sep=0pt}
  }

  \def\PlaceCopy#1#2#3#4#5#6{%
    \begin{scope}[rotate=#6]
      \coordinate (v#5#2#1) at (-2.672,7.683);
      \coordinate (v#3#2#1) at (-1.550,7.104);
      \coordinate (v#4#2#1) at (-2.647,6.417);
      \coordinate (v#2#5#1) at (2.672,7.683);
      \coordinate (v#4#5#1) at (1.550,7.104);
      \coordinate (v#3#5#1) at (2.647,6.417);
      \coordinate (v#5#4#1) at (-1.498,5.398);
      \coordinate (v#2#4#1) at (-1.993,4.196);
      \coordinate (v#3#4#1) at (-0.651,4.470);
      \coordinate (v#2#3#1) at (1.498,5.398);
      \coordinate (v#5#3#1) at (1.993,4.196);
      \coordinate (v#4#3#1) at (0.651,4.470);
      \fill[SWash] (v#5#2#1)--(v#2#5#1)--(v#3#5#1)--
        (v#5#3#1)--(v#4#3#1)--(v#3#4#1)--(v#2#4#1)--(v#4#2#1)--cycle;
      \coordinate (g#1) at (0,5.22);
    \end{scope}%
  }
  \PlaceCopy{1}{2}{3}{4}{5}{0}
  \PlaceCopy{2}{3}{4}{5}{1}{-72}
  \PlaceCopy{3}{4}{5}{1}{2}{-144}
  \PlaceCopy{4}{5}{1}{2}{3}{-216}
  \PlaceCopy{5}{1}{2}{3}{4}{-288}

  \foreach \u/\v in {
    351/153,412/214,523/325,134/431,245/542,
    341/143,452/254,513/315,124/421,235/532,
    241/142,352/253,413/314,524/425,135/531,
    251/152,312/213,423/324,534/435,145/541,
    231/132,342/243,453/354,514/415,125/521}{
    \draw[swapThree,bridge] (v\u)--(v\v);
  }

  \foreach \u/\v/\ang in {
    321/123/0,432/234/-72,543/345/-144,154/451/-216,215/512/-288}{
    \begin{scope}[rotate=\ang]
      \draw[swapThree,bridge] (v\u)
        .. controls (0.190,11.030) and (3.489,7.712) .. (5.196,7.152)
        .. controls (6.903,6.592) and (8.827,5.066) .. (9.473,3.078)
        .. controls (10.118,1.090) and (9.459,-1.275) .. (8.407,-2.732)
        .. controls (7.356,-4.188) and (6.637,-8.812) .. (v\v);
    \end{scope}
  }

  \foreach \u/\v in {
    521/251,132/312,243/423,354/534,415/145,
    421/241,532/352,143/413,254/524,315/135,
    351/531,412/142,523/253,134/314,245/425,
    341/431,452/542,513/153,124/214,235/325,
    321/231,432/342,543/453,154/514,215/125,
    451/541,512/152,123/213,234/324,345/435}{
    \draw[swapTwo,bridge] (v\u)--(v\v);
  }

  \foreach \u/\v/\w in {
    321/421/521,231/431/531,241/341/541,251/351/451,
    312/412/512,132/432/532,142/342/542,152/352/452,
    213/413/513,123/423/523,143/243/543,153/253/453,
    214/314/514,124/324/524,134/234/534,154/254/354,
    215/315/415,125/325/425,135/235/435,145/245/345}{
    \draw[replaceEdge] (v\u)--(v\v)--(v\w)--cycle;
    \foreach \id in {\u,\v,\w}{
      \node[numberedVertex] at (v\id) {\id};
    }
  }
  \foreach \i in {1,...,5}
    \node[text=SInk,font=\LARGE] at (g\i) {$G_{\i}$};
  \ifShowName
    \node[text=SInk,font=\huge] at (0,0) {$S_{5,3}$};
  \fi
  \pgfresetboundingbox
  \path (-9.82,-9.55) rectangle (9.82,10.0);
  \ifShowLegend
    \matrix[inner sep=0pt,column sep=5pt,ampersand replacement=\&]
  at (0,-10.30) {
  \draw[replaceEdge] (0,0)--(40pt,0); \&
  \node[keyText] {\LARGE $1$-edge}; \&[18pt]
  \draw[swapTwo] (0,0)--(40pt,0); \&
  \node[keyText] {\LARGE Swap $(1,2)$}; \&[18pt]
  \draw[swapThree] (0,0)--(40pt,0); \&
  \node[keyText] {\LARGE Swap $(1,3)$}; \\
};
  \fi
\end{tikzpicture}
    }
        \caption{The $(5,3)$-star graph $S_{5,3}$}
    \label{fig:S53}
\end{figure}
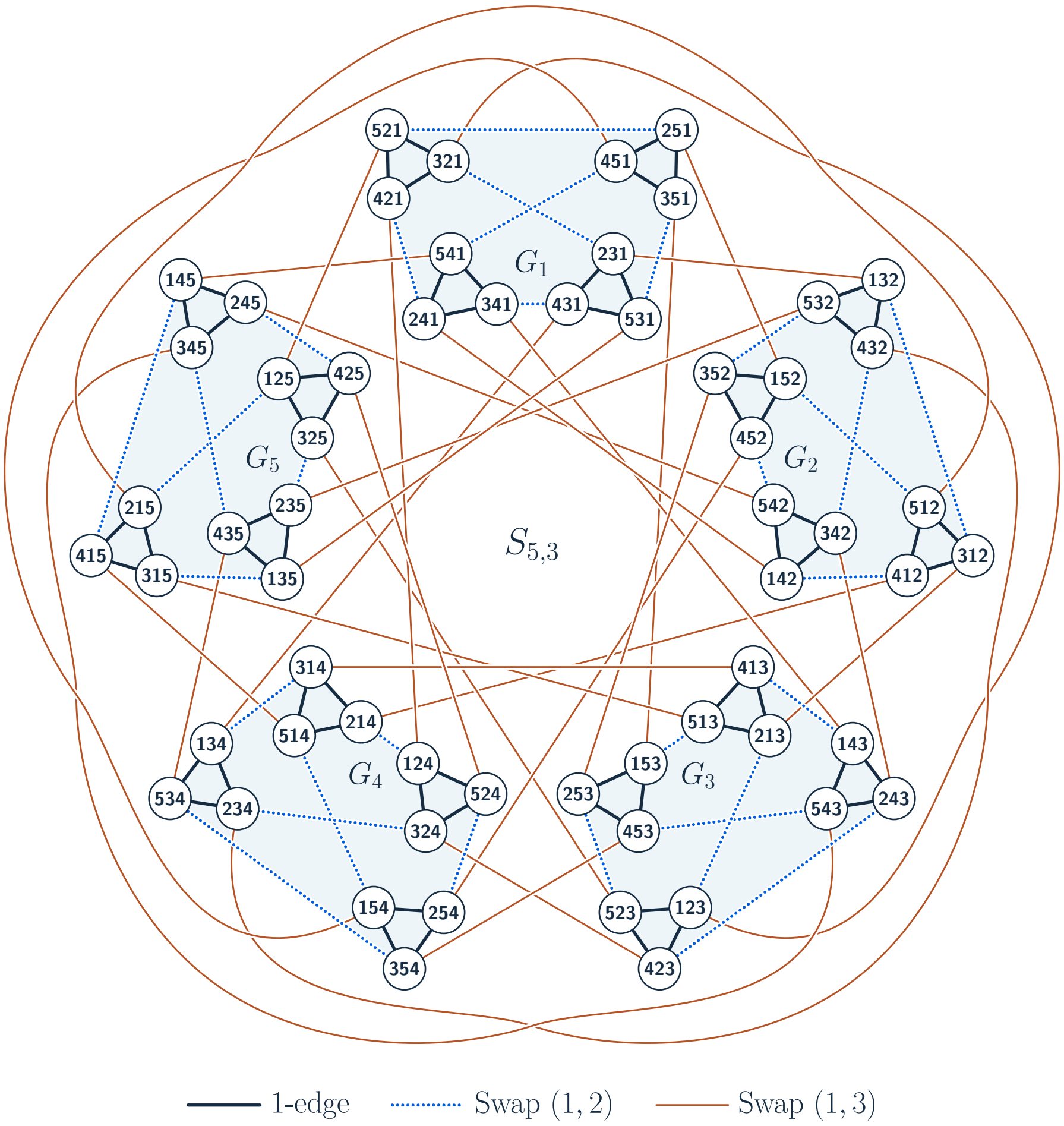

All vertices with the same last $k-1$ coordinates
form a clique of order $n-k+1$, called a
\emph{full $1$-clique}.
Observe that all full $1$-cliques partition $V(G)$.
Let $Q$ be a full $1$-clique.
Each vertex of $Q$ has $n-k$ neighbors in $Q$
and $k-1$ swap neighbors outside $Q$.
Moreover, no two distinct vertices of $Q$ share a
common swap neighbor.
If a vertex $w\notin Q$ has a neighbor in $Q$,
then exactly one of the last $k-1$ coordinates of $w$
differs from the corresponding coordinate of the
vertices in $Q$.
Exchanging the symbol in this position with the first
symbol of $w$ yields its unique neighbor in $Q$. Note that $\Sn$ can be decomposed
into $n$ vertex-disjoint copies of $S_{n-1,k-1}$. For example, Fig.~\ref{fig:S53} shows the $(5,3)$-star
graph $S_{5,3}$, where each shaded region indicates a subgraph $G_i\cong S_{4,2}$ for $i\in[n]$, and we write $ijk$ instead of the triple $(i,j,k)$ for brevity.


For a full $1$-clique $Q$, let $X\subseteq Q$.
Then every vertex of $Q\setminus X$ belongs to $N(X)$,
and the vertices of $X$ have $(k-1)|X|$ distinct
swap neighbors outside $Q$.
Thus, $|N(X)|=(n-k+1)-|X|+(k-1)|X|$.
Since $N[X]=N(X)\cup X$, we obtain
\begin{equation}\label{eq:clique}
    |N(X)|=n-k+1+(k-2)|X| \quad
    \text{and} \quad
    |N[X]|=|N(X)|+|X|.
\end{equation}






We recall some basic properties of $\Sn$. 
\begin{lemma}[\cite{Chiang1995,Chiang1998,Lv,Shangguan}]\label{lem:properties}
Let $2\leq k\leq n-1$. The following statements hold.
\begin{enumerate}
\item $\Sn$ is $(n-1)$-regular and $(n-1)$-connected.
\item Every cycle of length at most five is contained in a full $1$-clique.
\item Any two nonadjacent vertices have at most one common neighbor. The ends of a swap edge have no common neighbor, and the ends of a $1$-edge have exactly $n-k-1$ common neighbors.
\item For each $i\in[n]$, let $G_i$ be the subgraph induced by the vertices with last coordinate $i$. Then $G_i\cong S_{n-1,k-1}$ and $G_i$ is $(n-2)$-connected. Each vertex has exactly one neighbor outside its copy. For distinct $i,j\in[n]$, the edges between $G_i$ and $G_j$ form a matching of size
\begin{equation}\label{eq:matching}
 M=\frac{(n-2)!}{(n-k)!}.
\end{equation}
\end{enumerate}
\end{lemma}

The following result will be used to analyze the components of $G-F$ after vertex deletion.
\begin{lemma}[\cite{Lv}]\label{lem:lv}
Let $2\leq k\leq n-1$ and $0\leq g\leq n-k$.
If $F\subseteq V(\Sn)$ and $|F|\leq n+g(k-2)-2$,
then $\Sn-F$ is connected or has a component $L$ such that
$|V(\Sn)\setminus(F\cup V(L))|\leq g$.
\end{lemma}

\section{Neighborhood and component bounds for
\texorpdfstring{$(n,k)$}{(n,k)}-star graphs}




In this section, we give some neighborhood bounds for small vertex sets, and then consider the components that remain after vertex deletion. 

\begin{lemma}\label{lem:intersection}
Let $Q$ and $R$ be two distinct full $1$-cliques of $S_{n,k}$.
Then the following statements hold.
\begin{enumerate}
\item There is at most one edge between $Q$ and $R$.
\item If there is an edge between $Q$ and $R$, then
$N(Q)\cap N(R)=\varnothing$.
\item If there is no edge between $Q$ and $R$, then
$|N(Q)\cap N(R)|\leq 1$.
\item For any $X\subseteq Q$ with $X\neq \emptyset$ and $z \notin N[X]$, we have $|N(z)\cap N(X)|\leq 1$.
\end{enumerate}
\end{lemma}

\begin{proof}
Let $G = S_{k,n}$.
We call the last $k-1$ coordinates of a vertex its tail.
Recall that a full $1$-clique is uniquely determined
by the common tail of its vertices.
We first prove (1).
Suppose $uv\in E(G)$, with $u\in Q$ and $v\in R$.
Since $Q$ and $R$ are distinct full $1$-cliques,
$uv$ is a swap edge.
Thus, the tails of $Q$ and $R$ differ in exactly one
position, say $i$.
By definition, a swap edge is the only possible edge
between $Q$ and $R$.

We next prove (2).
Suppose $z\in N(Q)\cap N(R)$, and let $a$ be
the first symbol of $z$.
Since $z\notin Q\cup R$, the tails of $Q$ and $R$ are obtained
from the tail of $z$ by replacing one symbol with $a$.
Because $Q\neq R$, the two replacements occur in different positions.
Thus, the tails of $Q$ and $R$ differ in exactly two
positions.
By the argument in (1), there is no edge between
$Q$ and $R$.
This proves (2).

We now prove (3). Suppose $N(Q)\cap N(R)\neq\varnothing$. Let $z$ and $a$ be defined as above, and let $b$ and $c$ be the symbols exchanged with $a$ in the swaps from $z$ to $Q$ and $R$, respectively. It follows that $a$, $b$, and $c$ are pairwise distinct. Consider the two positions at which the tails of $Q$ and $R$ differ. In these positions, the tail of $z$ presents the pair of symbols $(b,c)$, while the tails of $Q$ and $R$ show the pairs  $(a,c)$ and $(b, a)$, respectively. Thus, among the pairs $(a,c)$ for $Q$ and $(b,a)$ for $R$, only the symbol $a$ appears twice. Since each swap changes exactly one symbol in the tail of $z$ to its first symbol, any common neighbor of $Q$ and $R$ must have $a$ as its first symbol. From the perspective of $Q$ and $R$ separately, the symbols different from $a$ at the positions where their tails differ must be the same original symbol from $z$. Furthermore, all other tail coordinates must agree with those of both $Q$ and $R$. Therefore, $z$ is uniquely determined by the tails of $Q$ and $R$, and hence $|N(Q)\cap N(R)|\leq 1$.

Finally, we prove (4). Suppose there are two distinct vertices $u,v\in N(z)\cap N(X)$. Since $G[X]$ is a clique, if $u$ and $v$ share a common neighbor in $X$, there is a path of length 2 between them; otherwise, there is a path of length 3 between them with all internal vertices in $X$. Since $z \notin N[X]$, this yields a $4$-cycle or a $5$-cycle formed by this path and the edges $zu$ and $zv$. By Lemma~\ref{lem:properties}(2), this cycle is contained in a full $1$-clique, implying that $z$ has a neighbor in $X$. This contradicts the assumption that $z \notin N[X]$.
This completes the proof.
\qedhere
\end{proof}

\begin{lemma}\label{lem:small}
Let $k \geq 3$, $n-k \geq 4$, and $X\subseteq V(S_{n,k})$ with $1\leq |X|\leq 7$.
Then the following statements hold.
\begin{enumerate}
\item $|N(X)|\geq n-k+1+(k-2)|X|$.
\item If $X$ is not contained in a full $1$-clique
    and either $|X|\leq 6$ or $S_{n,k}[X]$ is disconnected,
    then $|N(X)|\geq 2(n-k)+(k-2)|X|$.
\end{enumerate}
\end{lemma}

\begin{proof}
Let $G=S_{n,k}$, and let
$Q_1,\ldots,Q_r$ be the full $1$-cliques that meet $X$.
For each $i\in[r]$, let $X_i=X\cap Q_i$ and $a_i=|X_i|$.
Clearly, we have
\[
    \sum_{i=1}^{r}a_i=|X|
    \quad\text{and}\quad
    N[X]=\bigcup_{i=1}^{r}N[X_i].
\]

We first estimate $|N[X_i]\cap N[X_j]|$
for distinct $i,j\in[r]$.
Suppose there is no edge between $Q_i$ and $Q_j$.
Then every vertex in $N[X_i]\cap N[X_j]$ lies outside
both $Q_i$ and $Q_j$.
By Lemma~\ref{lem:intersection}(3),
    $|N[X_i]\cap N[X_j]|
    \leq |N(Q_i)\cap N(Q_j)|\leq 1$.
Suppose next that there is an edge between $Q_i$ and $Q_j$.
By Lemma~\ref{lem:intersection}(1) and (2), this edge is
unique and $N(Q_i)\cap N(Q_j)=\varnothing$.
Hence only the two endpoints of this edge can belong to
$N[X_i]\cap N[X_j]$, or equivalently, the edge joins $X_i$ and $X_j$.
Thus, $|N[X_i]\cap N[X_j]|\leq 2$.

By the inclusion-exclusion principle and Eq.~\eqref{eq:clique}, since each vertex of $Q_i$ has $k-1$ swap neighbors outside $Q_i$, we have
\begin{align*}
    |N(X)|
    &=|N[X]|-|X|\\
    &\geq \sum_{i=1}^{r}|N[X_i]|
    -\sum_{1\leq i<j\leq r}
    |N[X_i]\cap N[X_j]|-|X|\\
    &=\sum_{i=1}^{r}\bigl(n-k+1+(k-1)a_i\bigr)
    -\sum_{1\leq i<j\leq r}
    |N[X_i]\cap N[X_j]|-|X|\\
    &=r(n-k+1)+(k-2)|X|
    -\sum_{1\leq i<j\leq r}
    |N[X_i]\cap N[X_j]|.
\end{align*}
Since $|N[X_i]\cap N[X_j]|\leq 2$ for all distinct
$i,j\in[r]$, we obtain
\begin{equation}\label{eq:rough}
    |N(X)|\geq r(n-k+1)+(k-2)|X|-r(r-1).
\end{equation}

Let $e_s$ denote the number of swap edges in $G[X]$.
Then at most $e_s$ pairs of closed neighborhoods
intersect in two vertices, whereas
all other pairs share at most one vertex.
Thus,
\begin{equation}\label{eq:refined}
\begin{split}
    |N(X)| &\geq r(n-k+1)+(k-2)|X|-2e_{s}-(\binom{r}{2}-e_s) \\ 
    &= r(n-k+1)+(k-2)|X| - \binom{r}{2}-e_s.
\end{split}
\end{equation}
Note that Eqs.~\eqref{eq:rough} and \eqref{eq:refined}
hold for every nonempty subset $X$ of $V(G)$.
If $r=1$, then $X$ is contained in a full $1$-clique,
and (1) holds with equality by Eq.~\eqref{eq:clique}.
We may therefore assume $r\geq 2$.
Suppose first that $2\leq r\leq 4$.
Since $n-k\geq 4$, it follows from Eq.~\eqref{eq:rough} that
\begin{align*}
    |N(X)|
    &\geq r(n-k+1)+(k-2)|X|-r(r-1)\\
    &=2(n-k)+(k-2)|X|+(r-2)(n-k-r)\\
    &\geq 2(n-k)+(k-2)|X|.
\end{align*}
Hence both (1) and (2) hold for $2 \leq r \leq 4$.

Suppose next that $5\leq r\leq 7$.
We claim that $e_s\leq |X|$.
Let $H$ be the spanning subgraph of $G[X]$ consisting
of all its swap edges.
By Lemma~\ref{lem:properties}(2), every cycle of length
at most five in $G$ is contained in a full $1$-clique.
Since no swap edge lies in a full $1$-clique, every
cycle in $H$ has length at least six.
If $H$ is a forest, then $e_s\leq |X|-1$.
Otherwise, let $D$ be a shortest cycle in $H$.
Since $|X|\leq 7$, the length of $D$ is either six
or seven.
Moreover, $D$ has no chord.
If $V(D)=X$, then $e_s=|X|$.
Otherwise, $D$ is a $6$-cycle and there is exactly
one vertex $z\in X\setminus V(D)$.
If $z$ has two neighbors on $D$, then the shorter
path between them on $D$ has length at most three.
Together with the two edges joining $z$ to these
neighbors, this path forms a cycle of length at most
five, a contradiction.
Thus, $z$ has at most one neighbor on $D$.
It follows that $e_s\leq 7=|X|$.

Since $n-k\geq 4$ and $5\leq r\leq 7$, we have
\begin{align*}
    (r-2)(n-k+1)-\binom{r}{2}
    \geq 5(r-2)-\binom{r}{2}
    \geq 4.
\end{align*}
By Eq.~\eqref{eq:refined}, we obtain
\begin{align*}
    |N(X)|
    \geq r(n-k+1)+(k-2)|X|
    -\binom{r}{2}-e_s
    \geq 2(n-k)+(k-2)|X|+6-e_s.
\end{align*}
Since $e_s\leq |X|\leq 7$ and $n-k\geq 4$, we have $|N(X)|\geq 2(n-k)+(k-2)|X|-1
    \geq n-k+1+(k-2)|X|$.
This proves (1).

It remains to prove (2). From the premise of (2), 
if $|X|\leq 6$, then $e_s\leq |X|\leq 6$. Otherwise, we
suppose that $|X|=7$ and $G[X]$ is disconnected.
Then $H$ is also disconnected.
If $H$ is a forest, then $e_s\leq 6$.
Otherwise, by Lemma~\ref{lem:properties}(2),
$H$ consists of a $6$-cycle and an isolated
vertex, since every cycle in $H$ has length at least six.
Hence $e_s\leq 6$ in either case.
Consequently,
\[
    |N(X)|\geq 2(n-k)+(k-2)|X|+6-e_s
    \geq 2(n-k)+(k-2)|X|.
\]
This completes the proof.
\end{proof}

Next, we provide a stronger lower bound on $|N(X)|$
when $S_{n,k}[X]$ is disconnected and contains a cycle.

\begin{lemma}\label{lem:disconnected}
Let $k \geq 3$, $n-k \geq 4$, and $X\subseteq V(S_{n,k})$ with $4\leq |X|\leq 7$.
If $S_{n,k}[X]$ is disconnected and contains a cycle, then $|N(X)|\geq 2n+2k-7$.
\end{lemma}

\begin{proof}
Let $G = S_{n,k}$. Since $G[X]$ is disconnected, $X$ is not contained
in a full $1$-clique.
Suppose first that $5\leq |X|\leq 6$.
By Lemma~\ref{lem:small}(2), we have
\begin{align*}
    |N(X)|
    &\geq 2(n-k)+(k-2)|X|\\
    &\geq 2(n-k)+5(k-2)\\
    &=2n+3k-10\\
    &\geq 2n+2k-7,
\end{align*}
where the last inequality holds because $k\geq 3$. 
Suppose next that $|X|=7$.
Similar to the proof of Lemma~\ref{lem:small}, let $r$
be the number of full $1$-cliques that meet $X$,
and let $e_s$ be the number of swap edges in $G[X]$.
If $2\leq r\leq 3$, by Eq.\eqref{eq:rough}, we have 
$|N(X)|\geq 2(n-k)+7(k-2)$.
Suppose that $4\leq r\leq 7$.
By Lemma~\ref{lem:properties}(2), the spanning
subgraph of $G[X]$ formed by its swap edges contains
no cycle of length less than six.
Since this subgraph is disconnected and has seven
vertices, it is either a forest or the disjoint
union of a $6$-cycle and an isolated vertex.
Hence $e_s\leq 6$.
By Eq.\eqref{eq:refined} and $n-k\geq 4$, we obtain
\begin{align*}
    |N(X)|
    &\geq r(n-k+1)+7(k-2)-\binom{r}{2}-6\\
    &\geq 2(n-k)+7(k-2)
          +\frac{(r-4)(7-r)}{2}\\
    &\geq 2(n-k)+7(k-2).
\end{align*}
Thus, in either case,
\[
    |N(X)|\geq 2n+5k-14\geq 2n+2k-7,
\]
since $k\geq 3$.

It remains to consider the case $|X|=4$.
Since $G[X]$ is disconnected and contains a cycle,
it consists of a triangle, say $Z$, and an isolated vertex $y$.
By Lemma~\ref{lem:properties}(2), $Z$ is contained
in a full $1$-clique.
Hence, by Eq.\eqref{eq:clique},
\[
    |N(Z)|=n-k+1+3(k-2)=n+2k-5.
\]
Since $y\notin N[Z]$, by Lemma~\ref{lem:intersection}(4), 
we have $|N(y)\cap N(Z)|\leq 1$.
Moreover, $N(X)=N(Z)\cup N(y)$ and $|N(y)|=n-1$ by Lemma~\ref{lem:properties}(1).
It follows that
\begin{align*}
    |N(X)|
    &=|N(Z)|+|N(y)|-|N(Z)\cap N(y)|\\
    &\geq (n+2k-5)+(n-1)-1\\
    &=2n+2k-7.
\end{align*}
This completes the proof.
\end{proof}




The next lemma provides a bound on the number of vertices outside the largest
component of $S_{n,k}-F$, regardless of whether the resulting graph is disconnected or connected.
To state the bound, we define 
\begin{equation}\label{eq:T}
 \T=\min\{2n+2k-7,\ n+5k-9\}.
\end{equation}
where $k\geq 3$ and $n-k\geq 4$.

\begin{lemma}\label{lem:large}
Let $k\geq 3$ and $n-k\geq 4$.
If $F\subseteq V(S_{n,k})$ and $|F|\leq \T-1$, then $S_{n,k}-F$
has a component $L$ such that
$|V(S_{n,k})\setminus(F\cup L)|\leq 7$.
\end{lemma}

\begin{proof}
Let $G=S_{n,k}$.
Since $k\geq 3$ and $n-k\geq 4$, we have $n\geq 7$.
The proof relies on the following two claims.

\medskip
\noindent\textbf{Claim 1.}
The assertion holds for $n\geq 10$.

\begin{proof}[\normalfont\bfseries Proof of Claim 1]
\renewcommand{\qedsymbol}{\ensuremath{\blacksquare}}

Let $g=\min\{n-k,7\}$.
By Lemma~\ref{lem:lv}, it suffices to show that
$\T-1\leq n+g(k-2)-2$.
Suppose first that $n-k\geq 7$.
Then $g=7$.
Since $k\geq 3$, we have
\[
    \T-1\leq n+5k-10
    \leq n+7(k-2)-2.
\]
Suppose next that $4\leq n-k\leq 6$.
Then $g=n-k$ and $k\geq n-6\geq 4$.
Since $n\geq 10$ and $n-k\geq 4$, we have $n+g(k-2)-2-(2n+2k-8)
    =(n-10)+(k-4)(n-k-4)
    \geq 0$.
It follows that
\[
    \T-1\leq 2n+2k-8
    \leq n+g(k-2)-2.
\]

Thus, in either case, $|F|\leq n+g(k-2)-2$.
By Lemma~\ref{lem:lv}, $G-F$ has a component $L$
such that
$|V(G)\setminus(F\cup L)|\leq g\leq 7$.
\end{proof}

\medskip
\noindent\textbf{Claim 2.}
The assertion holds for $(n,k)\in\{(7,3),(8,3),(9,3),(8,4),(9,4),(9,5)\}$.

\begin{proof}[\normalfont\bfseries Proof of Claim 2]
\renewcommand{\qedsymbol}{\ensuremath{\blacksquare}}

Let $f=|F|$.
Since $k\leq n-4$ and $n\leq 9$, we have
\[
    f\leq \T-1\leq 2n+2k-8
    \leq 4n-16<3(n-2).
\]
For each $i\in[n]$, let $G_i$ be the subgraph of $G$
induced by the vertices with last symbol $i$.
By Lemma~\ref{lem:properties}(4),
$G_i\cong S_{n-1,k-1}$.
Let $F_i=F\cap V(G_i)$ and $f_i=|F_i|$ for each
$i\in[n]$.
Set
\[
    I=\{i\in[n]:f_i\geq n-2\},
    \qquad J=[n]\setminus I.
\]
We call $G_i$ a bad copy if $i\in I$ and a good copy if $i\in J$.
Since $f<3(n-2)$, we have $|I|\leq 2$ and $|J|\geq n-2\geq 5$.
Moreover, $G_j-F_j$ is connected for each $j\in J$ because $G_j$ is $(n-2)$-connected by Lemma~\ref{lem:properties}(1) and $f_j\leq n-3$.

We first show that all surviving vertices in the good
copies belong to the same component of $G-F$.
By Eq.\eqref{eq:matching}, there are
$M=(n-2)!/(n-k)!$ edges between any two distinct copies.
Since $k\geq 3$, we have $M\geq n-2$.
Each vertex has exactly one external neighbor.
Thus, deleting $F$ destroys at most $f$ edges between
distinct copies.
Since $f<3(n-2)\leq 3M$, at most two pairs of good
copies lose all edges between them.

Let $G'$ be the graph with vertex set $J$ in which
two distinct vertices $i$ and $j$ are adjacent
if and only if there is an edge between $G_i-F_i$
and $G_j-F_j$.
Then $G'$ is obtained from $K_{|J|}$ by deleting
at most two edges.
Since $|J|\geq 5$, $G'$ is connected.
It follows that all surviving vertices in the good
copies belong to the same component of $G-F$.
Let $L$ be this component, and put
\[
    H=V(G)\setminus(F\cup L),\qquad
    H_i=H\cap V(G_i)\quad (i\in I).
\]
Then $H=\bigcup_{i\in I}H_i$.
The aim is to show $|H|\leq 7$.
Suppose, to the contrary, that $|H|\geq 8$.
Then $1\leq |I|\leq 2$.
Since no edge joins $H$ and $L$, we have
$N(H)\subseteq F$ and $N_{G_i}(H_i)\subseteq F_i$
for each $i\in I$.
We consider two cases.

\medskip
\noindent\textbf{Case 1.} $I=\{i\}$.
\medskip

Every vertex of $H$ has an external neighbor in a good copy.
In addition, all external neighbors of vertices in $H$ are distinct and must lie in $F\setminus F_i$.
Otherwise, some vertex of $H$ would belong to $L$.
Hence, $8\leq |H|\leq f-f_i$.
If $k=3$, by Eq.~\eqref{eq:T}, $f\leq (n+5k-9)-1=n+5$ and $f_i\geq n-2$.
Thus, $f-f_i\leq (n+5)-(n-2)=7$, a contradiction.

We assume that $k\geq 4$.
Since $n\leq 9\leq 2k+1$, we have
\begin{align*}
    f_i
    \leq f-8
    \leq (\T-1)-8
    \leq (2n+2k-7)-9
    \leq (n-1)+4(k-3)-2.
\end{align*}
Recall that $G_i\cong S_{n-1,k-1}$ and
$(n-1)-(k-1)=n-k\geq 4$.
Applying Lemma~\ref{lem:lv} to $G_i$ with $g=4$,
we obtain a component $P$ of $G_i-F_i$ such that
$|V(G_i)\setminus(F_i\cup P)|\leq 4$.

Since $|V(G_i)|=\frac{(n-1)!}{(n-1-k)!}\geq (n-1)(n-2)>2(n+k-1)\geq \T+5\geq f+4$ when $4\leq k\leq n-4$, we have $|P|\geq |V(G_i)|-f_i-4
    >f-f_i\geq |H|$.
Thus $P$ cannot be contained in $H$.
Since $P$ is connected, it follows that $P\subseteq L$.
Hence $|H|\leq |V(G_i)\setminus(F_i\cup P)|
    \leq 4$,
a contradiction.

\medskip
\noindent\textbf{Case 2.} $I=\{i,j\}$.
\medskip

Let $A_i$ be the set of vertices in $H_i$ whose
external neighbors lie in $G_j$, and let
$B_i=H_i\setminus A_i$.
Define $A_j$ and $B_j$ similarly.
The vertices in $B_i\cup B_j$ have distinct external
neighbors in the good copies.
All these neighbors belong to $F\setminus(F_i\cup F_j)$,
since no edge joins $H$ and $L$.
Therefore,
\begin{align*}
    |B_i|+|B_j|
    &\leq f-f_i-f_j\\
    &\leq 2n+2k-8-2(n-2)\\
    &=2k-4.
\end{align*}

We next show that $|A_i|\leq 1$.
Since an external edge exchanges the first and last
symbols, every vertex of $A_i$ has first symbol $j$.
Moreover, every vertex of $G_i$ has at most one
neighbor in $G_i$ with first symbol $j$.
Indeed, if $j$ occurs in a later position, it can
be moved to the first position only by a swap.
If $j$ is absent, the first symbol must be replaced
by $j$.
A vertex with first symbol $j$ has no such neighbor.
Thus $A_i$ is independent, and any two distinct
vertices of $A_i$ have no common neighbor in $G_i$.
Since $G_i$ is $(n-2)$-regular, we have
$|N_{G_i}(A_i)|=(n-2)|A_i|$.
On the other hand, since $H_i=A_i\cup B_i$ and
$N_{G_i}(H_i)\subseteq F_i$, we have
$N_{G_i}(A_i)\subseteq F_i\cup B_i$.
It follows that
\begin{align*}
    (n-2)|A_i|
    \leq f_i+|B_i|
    \leq f_i+|B_i|+|B_j|
    \leq f-f_j
    <3(n-2)-(n-2)
    =2(n-2).
\end{align*}
Hence $|A_i|\leq 1$.
By symmetry, $|A_j|\leq 1$.
Consequently,
\begin{align*}
    8\leq |H|
    =|A_i|+|A_j|+|B_i|+|B_j|
    \leq 2+(2k-4)
    =2k-2.
\end{align*}

Since $k\leq n-4\leq 5$, we must have $k=5$
and $n=9$.
In this case, by Eq.~\eqref{eq:T}, $f\leq \T-1=20$ and
$|B_i|+|B_j|\leq 6$.
It follows that $|H_i|,|H_j|\leq 7$.
Since $|H|\geq 8$, both $H_i$ and $H_j$ are nonempty.
For each $\ell\in\{i,j\}$, we have
$G_\ell\cong S_{8,4}$ and $1\leq |H_\ell|\leq 7$.
By Lemma~\ref{lem:small}(1),
\[
    f_\ell\geq |N_{G_\ell}(H_\ell)|
    \geq 5+2|H_\ell|.
\]
Summing these two inequalities, we have
\[
    20\geq f\geq f_i+f_j
    \geq 10+2(|H_i|+|H_j|)
    =10+2|H|.
\]
Thus $|H|\leq 5$, a contradiction.

In either case, a contradiction arises.
Therefore, $|H|\leq 7$.
\end{proof}

Since $3\leq k\leq n-4$, Claim~1 and Claim~2 cover
all possible pairs $(n,k)$.
This completes the proof.
\end{proof}

\section{Main results}
We first construct two pairs of cyclic fault sets that are
indistinguishable under the PMC model.
By Eq.~\eqref{eq:model-order}, the resulting upper bounds also
hold under the MM$^{*}$ model.
For the lower bound, we establish a sufficient condition
for cyclic $t$-diagnosability and apply it to $\Sn$.

We use the following observation in both constructions.
If $X\subseteq V(S_{n,k})$ meets at most two full $1$-cliques,
then $\Sn-N[X]$ contains a triangle.
Indeed, there are $n!/(n-k+1)!>2$ full $1$-cliques in $\Sn$.
Choose one of them, say $R$, that is disjoint from $X$.
By Lemma~\ref{lem:intersection}(1), at most one edge joins
$R$ to each full $1$-clique that meets $X$.
Thus $|R\cap N(X)|\leq 2$.
If $n-k\geq 4$, then $|R|=n-k+1\geq 5$, so at least three vertices of $R$
lie outside $N[X]$, as required.

\begin{lemma}\label{lem:upper1}
For each $\Mod\in\{\PMC,\MM\}$, we have
$\ct_{\Mod}(\Sn)\leq 2n+2k-7$.
\end{lemma}

\begin{figure}[htb]
\centering
\resizebox{.60\linewidth}{!}{%
\begin{tikzpicture}[x=1cm,y=1cm,line cap=round,line join=round,
                    font=\large,inner sep=1.2pt]
  \definecolor{Ink}{HTML}{152C41}
  \definecolor{Swap}{HTML}{145BBB}
  \definecolor{Fault}{HTML}{B3362A}
  \definecolor{Neighbour}{HTML}{99503E}
  \definecolor{Soft}{HTML}{EFF6FE}
  \definecolor{Warm}{HTML}{FFF3EE}
  \tikzset{
    edgeZ/.style={draw=Ink,line width=1.32pt},
    edgeX/.style={draw=Ink,line width=1.15pt},
    swapZU/.style={draw=Swap,line width=1.85pt,
        dash pattern=on 0pt off 3.15pt},
    sample/.style={draw=Ink!78,line width=.86pt},
    vertex/.style={circle,draw=Ink,fill=Ink,inner sep=0pt,
        minimum size=7.4pt,line width=.55pt},
    oldfault/.style={vertex,draw=Fault,fill=Fault,minimum size=7pt},
    newfault/.style={vertex,draw=Swap,fill=white,
        line width=1.55pt,minimum size=9pt},
    boxlabel/.style={fill=white,inner sep=2pt},
    nbhd/.style={draw=Neighbour!85,line width=.75pt}
  }
  \path[draw=Swap,fill=Soft,line width=1pt,
        dash pattern=on 5pt off 3pt,rounded corners=12pt]
    (0,-1.98) -- (15,-1.98) -- (15,1.98) -- (12.86,1.98)
    -- (10.54,4.96) -- (9.03,4.96) -- (7.47,1.98) -- (0,1.98)
    -- cycle;
  \draw[draw=Ink,line width=.95pt,rounded corners=11pt,fill=white]
    (.42,-1.49) rectangle (14.58,1.49);
  \node[boxlabel,text=Ink] at (13.83,1.49) {$F_1$};
  \node[boxlabel,text=Swap] at (13.83,1.98) {$F_2$};
  \def\LeftN{(4.37,0) ellipse [x radius=3.64cm,y radius=1.18cm]}
  \def\RightN{(10.63,0) ellipse [x radius=3.64cm,y radius=1.18cm]}
  \fill[Warm] \LeftN;
  \fill[Warm] \RightN;
  \begin{scope}
    \clip \LeftN;
    \fill[Fault!20] \RightN;
  \end{scope}
  \draw[nbhd] \LeftN;
  \draw[nbhd] \RightN;
  \node[text=Ink] at (4.05,-.63) {$N(Z)$};
  \node[text=Ink] at (10.95,-.63) {$N(x)$};
  \coordinate (a) at (1.64,4.33);
  \coordinate (b) at (3.41,2.60);
  \coordinate (z) at (5.18,4.33);
  \coordinate (u) at (7.50,.13);
  \coordinate (x) at (9.82,4.33);
  \draw[edgeZ] (a) -- (b) -- (z) -- cycle;
  \node[text=Ink] at (3.41,3.75) {$Z$};
  \foreach \p/\t in {a/1.64,b/3.41,z/5.18,x/9.82,x/11.59,x/13.36}{
    \draw[sample,preaction={draw=white,solid,line width=2.3pt}] (\p) -- (\t,.13);
    \node[oldfault] at (\t,.13) {};
  }
  \foreach \t in {2.525,4.295,6.34,8.66,10.705,12.475}
    \node[text=Ink,inner sep=0pt] at (\t,.13) {$\cdots$};
  \draw[swapZU,preaction={draw=white,solid,line width=3.25pt}] (z) -- (u);
  \draw[edgeX,preaction={draw=white,solid,line width=2.7pt}] (u) -- (x);
  \foreach \p in {a,b,z} \node[vertex] at (\p) {};
  \node[oldfault,minimum size=8.2pt] at (u) {};
  \node[newfault] at (x) {};
  \node[right=7pt,text=Ink] at (z) {$z$};
  \node[right=7pt,text=Swap] at (x) {$x$};
  \node[below=7pt,text=Ink] at (u) {$u$};
\end{tikzpicture}%
}
\caption{The cyclic fault sets $F_1=N(Z)\cup N(x)$ and
$F_2=F_1\cup\{x\}$ for the upper bound $2n+2k-7$.
The dotted swap edge $zu$ joins the full $1$-cliques $Q_1$ and $Q_2$.}
\label{fig:upper1}
\end{figure}
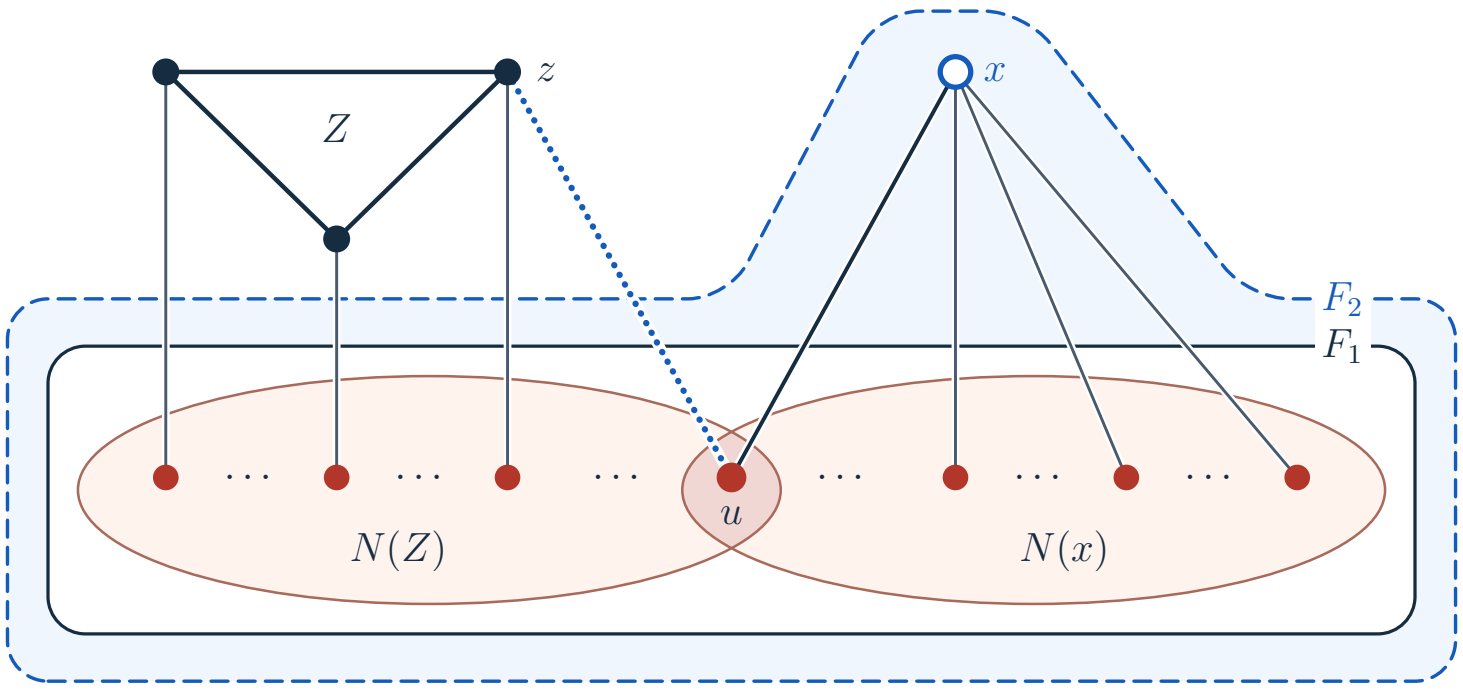

\begin{proof}
Let $zu$ be a swap edge, and let $Q_1$ and $Q_2$ be the
full $1$-cliques containing $z$ and $u$, respectively.
Since the swap changes one of the last $k-1$ coordinates,
$Q_1\neq Q_2$.
Choose $Z\subseteq Q_1$ with $|Z|=3$ such that $z\in Z$,
and let $x\in Q_2\setminus\{u\}$.
Then $S_{n,k}[Z]$ is a triangle.
By Lemma~\ref{lem:intersection}(1), $zu$ is the only edge
between $Q_1$ and $Q_2$, so $x\notin N[Z]$.
Since $u$ is adjacent to both $z$ and $x$,
Lemma~\ref{lem:intersection}(4) implies $N(Z)\cap N(x)=\{u\}$.

Let $X=Z\cup\{x\}$, $F_1=N(X)$ and $F_2=F_1\cup\{x\}$.
Since $x\notin N[Z]$, we have $F_1=N(Z)\cup N(x)$ (see Fig.~\ref{fig:upper1}).
By Eq.~\eqref{eq:clique} and the $(n-1)$-regularity of $\Sn$,
\begin{align*}
    |F_1|
    &=|N(Z)|+|N(x)|-|N(Z)\cap N(x)|\\
    &=(n-k+1)+3(k-2)+(n-1)-1\\
    &=2n+2k-7.
\end{align*}
As $x\notin F_1$, we have $|F_2|=2n+2k-6$.

We next show that $F_1$ and $F_2$ are cyclic fault sets.
Since $Z\cap F_2=\varnothing$ and $N(Z)\subseteq F_1\subseteq F_2$,
the triangle $S_{n,k}[Z]$ is a component of both $S_{n,k}-F_1$ and $S_{n,k}-F_2$.
Since $X$ meets only $Q_1$ and $Q_2$, the preceding observation yields a triangle in $S_{n,k}-N[X]$.
Since $F_1\subseteq F_2\subseteq N[X]$, this triangle survives in both graphs and lies in a component distinct from $S_{n,k}[Z]$.

Finally, $F_1\triangle F_2=\{x\}$ and $N(x)\subseteq F_1$.
Thus, no edge joins $F_1\triangle F_2$ to
$V(S_{n,k})\setminus(F_1\cup F_2)$.
By Lemma~\ref{lem:pmc}, $F_1$ and $F_2$ are indistinguishable
under the PMC model.
Since $\max\{|F_1|,|F_2|\}=2n+2k-6$, we have
$\ct_{\PMC}(S_{n,k})\leq 2n+2k-7$.
The result follows from Eq.~\eqref{eq:model-order}.
\end{proof}

\begin{lemma}\label{lem:upper2}
If $n-k\geq 5$, then $\ct_{\Mod}(\Sn)\leq n+5k-9$
for each $\Mod\in\{\PMC,\MM\}$.
\end{lemma}

\begin{proof}
Since each full $1$-clique has order $n-k+1\geq 6$,
we may choose two disjoint sets $U_1$ and $U_2$ of three
vertices each in the same full $1$-clique.
Let $U=U_1\cup U_2$ and set $F_i=N(U)\cup U_i$ for $i=1,2$ (see Fig.~\ref{lem:upper2}).
Since $N(U)\cap U=\varnothing$, it follows from
Eq.~\eqref{eq:clique} that
\[
    |F_1|=|F_2|=|N(U)|+3
    =(n-k+1)+6(k-2)+3=n+5k-8.
\]

The three vertices of $U_2$ form a triangle in $S_{n,k}-F_1$.
Since $N(U_2)\subseteq N(U)\cup U_1=F_1$,
this triangle is a component of $S_{n,k}-F_1$.
Similarly, $G[U_1]$ is a component of $S_{n,k}-F_2$.
By the earlier observation in this section,
$G-N[U]$ contains a triangle.
Since $F_1\cup F_2=N[U]$, this triangle survives in both
graphs and lies in a component disjoint from $U$.
Hence, $F_1$ and $F_2$ are cyclic fault sets.

By construction, $F_1\triangle F_2=U$ and
$F_1\cap F_2=N(U)$.
Thus no edge joins $F_1\triangle F_2$ to
$V(S_{n,k})\setminus(F_1\cup F_2)$.
By Lemma~\ref{lem:pmc}, the two fault sets are indistinguishable
under the PMC model.
Since both sets have size $n+5k-8$, we obtain
$\ct_{\MM}(S_{n,k})\leq\ct_{\PMC}(S_{n,k})\leq n+5k-9$
by Eq.~\eqref{eq:model-order}.
\end{proof}

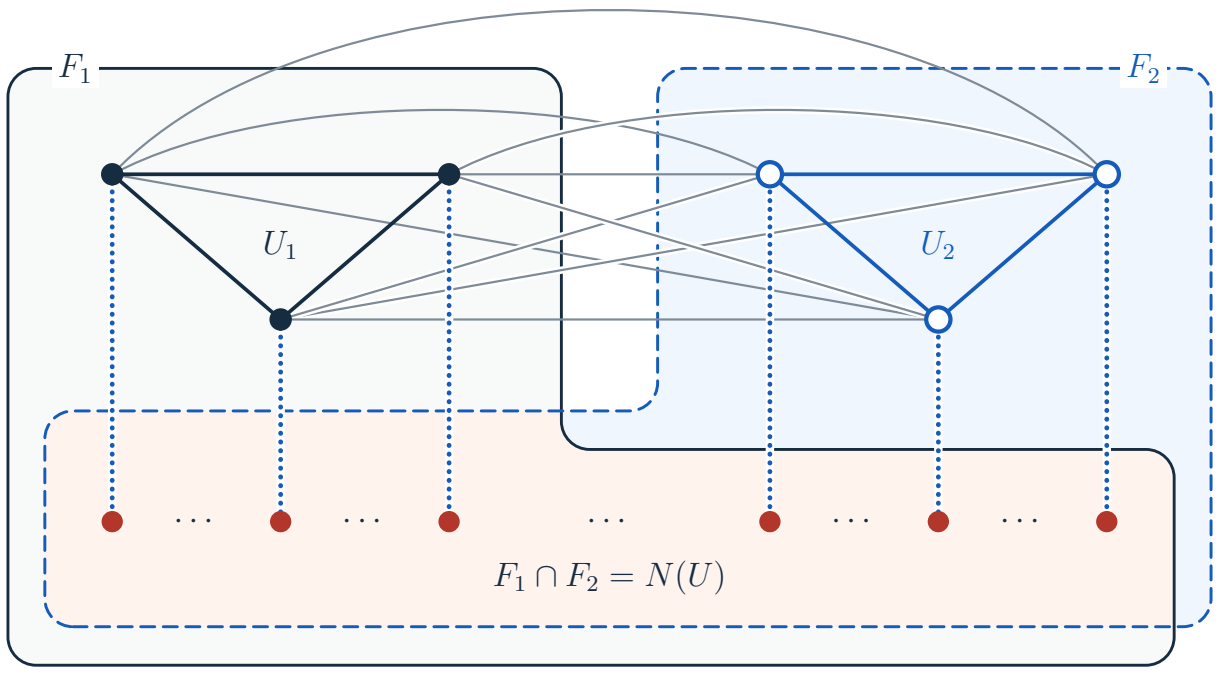
\begin{figure}[htb]
\centering
\resizebox{.50\linewidth}{!}{%
\begin{tikzpicture}[x=1cm,y=1cm,line cap=round,line join=round,
                    font=\large,inner sep=1.2pt]
  \definecolor{Ink}{HTML}{152C41}
  \definecolor{Swap}{HTML}{145BBB}
  \definecolor{Fault}{HTML}{B3362A}
  \definecolor{Soft}{HTML}{EFF6FE}
  \definecolor{Warm}{HTML}{FFF3EE}
  \tikzset{
    firstBox/.style={draw=Ink,line width=1.02pt,rounded corners=10pt},
    secondBox/.style={draw=Swap,line width=1.04pt,rounded corners=10pt,
                     dash pattern=on 5pt off 3pt},
    cliqueEdge/.style={draw=Ink!55,line width=.78pt},
    bridgeU/.style={preaction={draw=white,solid,line width=2.6pt}},
    outerEdge/.style={draw=Swap,line width=1.72pt,
        dash pattern=on 0pt off 3pt,preaction={draw=white,solid,line width=3pt}},
    vertexA/.style={circle,draw=Ink,fill=Ink,inner sep=0pt,
        minimum size=7.4pt,line width=.55pt},
    faultU/.style={vertexA,draw=Fault,fill=Fault,minimum size=7pt},
    vertexB/.style={vertexA,draw=Swap,fill=white,
        line width=1.5pt,minimum size=8.6pt},
    boxlabel/.style={fill=white,inner sep=2pt}
  }
  \useasboundingbox (-.04,-1.70) rectangle (15.04,6.57);
  \def\setOne{(0,-1.66) -- (14.54,-1.66) -- (14.54,1.03)
       -- (6.90,1.03) -- (6.90,5.78) -- (0,5.78) -- cycle}
  \def\setTwo{(.46,-1.18) -- (15,-1.18) -- (15,5.78)
       -- (8.10,5.78) -- (8.10,1.51) -- (.46,1.51) -- cycle}
  \path[rounded corners=10pt,fill=Ink!3] \setOne;
  \path[rounded corners=10pt,fill=Soft] \setTwo;
  \begin{scope}
    \clip[rounded corners=10pt] \setOne;
    \path[rounded corners=10pt,fill=Warm] \setTwo;
  \end{scope}
  \draw[firstBox] \setOne;
  \draw[secondBox] \setTwo;
  \node[boxlabel,text=Ink] at (.84,5.78) {$F_1$};
  \node[boxlabel,text=Swap] at (14.16,5.78) {$F_2$};
  \coordinate (a) at (1.30,4.46);
  \coordinate (b) at (3.40,2.65);
  \coordinate (c) at (5.50,4.46);
  \coordinate (d) at (9.50,4.46);
  \coordinate (e) at (11.60,2.65);
  \coordinate (f) at (13.70,4.46);
  \begin{scope}[cliqueEdge]
    \draw[overlay] (a) .. controls (3.9,7.19) and (11.1,7.19) .. (f);
    \draw (a) .. controls (3.3,5.53) and (7.5,5.53) .. (d);
    \draw[bridgeU] (c) .. controls (7.5,5.53) and (11.7,5.53) .. (f);
    \draw (a) -- (e);
    \draw[bridgeU] (b) -- (f);
    \draw[bridgeU] (b) -- (d);
    \draw[bridgeU] (c) -- (e);
    \draw (b) -- (e)  (c) -- (d);
  \end{scope}
  \foreach \v/\t in {a/1.30,b/3.40,c/5.50,d/9.50,e/11.60,f/13.70}{
    \draw[outerEdge] (\v) -- (\t,.13);
    \node[faultU] at (\t,.13) {};
  }
  \foreach \t in {2.35,4.45,7.50,10.55,12.65}
    \node[text=Ink,inner sep=0pt] at (\t,.13) {$\cdots$};
  \node[text=Ink] at (7.50,-.57) {$F_1\cap F_2=N(U)$};
  \draw[draw=Ink,line width=1.32pt] (a) -- (b) -- (c) -- cycle;
  \draw[draw=Swap,line width=1.32pt] (d) -- (e) -- (f) -- cycle;
  \foreach \v in {a,b,c} \node[vertexA] at (\v) {};
  \foreach \v in {d,e,f} \node[vertexB] at (\v) {};
  \node[text=Ink] at (3.40,3.58) {$U_1$};
  \node[text=Swap] at (11.60,3.58) {$U_2$};
\end{tikzpicture}%
}
\caption{The cyclic fault sets $F_i=N(U)\cup U_i$ $(i=1,2)$
for the upper bound $n+5k-9$.}
\label{fig:upper2}
\end{figure}

Recall that $\T=\min\{2n+2k-7,n+5k-9\}$.
If $n+5k-9<2n+2k-7$, then $n-k>2k-2\geq 4$.
Thus, Lemma~\ref{lem:upper2} applies whenever the second term is smaller than the first.
Together with Lemma~\ref{lem:upper1}, this yields
\begin{equation}\label{eq:upper}
    \ct_{\Mod}(\Sn)\leq \T,\qquad \Mod\in\{\PMC,\MM\}.
\end{equation}

The following lemma gives a sufficient condition for a regular
graph to be cyclic $t$-diagnosable under both models.

\begin{lemma}\label{lem:criterion}
Let $G$ be an $r$-regular graph with $r\geq 4$, and let
$h\geq 6$ and $t\geq 1$ be integers.
Suppose that the following conditions hold.
\begin{enumerate}
    \item For every $S\subseteq V(G)$ with $|S|\leq t-1$,
    the graph $G-S$ has a component $L$ such that
    $|L|>2t$ and $|V(G)\setminus(S\cup L)|\leq h$.
    \item For every $X\subseteq V(G)$ with $4\leq |X|\leq h$,
    we have $|N_G(X)|\geq t$ whenever $G[X]$ is disconnected
    and contains a cycle.
    \item If $X\subseteq V(G)$ and $6\leq |X|\leq h$,
    then $|N_G(X)|\geq t-2$.
\end{enumerate}
Then $G$ is cyclic $t$-diagnosable under both the PMC
and MM$^{*}$ models.
\end{lemma}

\begin{proof}
By Lemma~\ref{lem:pmc} and Lemma~\ref{lem:mm}, it suffices to
prove the result under the MM$^{*}$ model.
Suppose, to the contrary, that two distinct cyclic fault sets
$F_1$ and $F_2$ of size at most $t$ are indistinguishable
under this model.
Let
\[
    S=F_1\cap F_2,\quad A=F_1\setminus F_2,\quad
    B=F_2\setminus F_1,\quad C=V(G)\setminus(F_1\cup F_2).
\]
Define $s=|S|$. Then
\begin{equation}\label{eq:budget}
    s+\max\{|A|,|B|\}=\max\{|F_1|,|F_2|\}\leq t.
\end{equation}
Since $A\cup B\neq\varnothing$, we have $s\leq t-1$.
By condition (1), $G-S$ has a component $L$ of order
greater than $2t$ such that at most $h$ vertices of $G-S$
lie outside $L$.
Let $H=V(G)\setminus(S\cup L)$.
Then $|H|\leq h$ and $N_G(H)\subseteq S$.

We first show that $L\subseteq C$.
Let $W$ be the set of isolated vertices in $G[C]$.
By Lemma~\ref{lem:mm}, each vertex of $W$ has at most
one neighbor in $A$ and at most one in $B$.
It therefore has at least $r-2$ neighbors in $S$.
Counting the edges between $W$ and $S$, we have
$(r-2)|W|\leq rs$.
Since $r\geq 4$, we have $|W|\leq 2s$.
By Eq.~\eqref{eq:budget},
\[
    |A\cup B\cup W|\leq 2\max\{|A|,|B|\}+|W|\leq 2(t-s)+2s=2t.
\]

Since each vertex of $C\setminus W$ has a neighbor in $C$,
by Lemma~\ref{lem:mm}, it has no neighbor in $A\cup B$.
Also, no edge joins $C\setminus W$ to $W$.
Thus, no edge joins $C\setminus W$ to $A\cup B\cup W$.
Since these two sets partition $V(G)\setminus S$ and
$|L|>2t$, we have $L\subseteq C\setminus W$.
Consequently, $A\cup B\cup W\subseteq H$.

We next show that $G[H\cap C]$ is a forest.
Suppose that $G[H\cap C]$ contains a cycle.
All vertices of this cycle lie in $C\setminus W$.
Since $H$ also contains the nonempty set $A\cup B$
and no edge joins $C\setminus W$ to $A\cup B\cup W$,
the graph $G[H]$ is disconnected and $N_G(H)\subseteq S$.
The cycle has at least three vertices, and $A\cup B$ contains
at least one more vertex of $H$.
Hence $4\leq |H|\leq h$.
Condition (2) now gives $s\geq |N_G(H)|\geq t$,
contrary to $s\leq t-1$.
Since $L\subseteq C$, deleting $A$ or $B$ from $G-S$
leaves $L$ as a component.
Since $F_1$ and $F_2$ are cyclic fault sets, each of
$G-F_1$ and $G-F_2$ contains a cycle outside $L$.
The vertex sets outside $L$ in these two graphs are
$H\setminus A$ and $H\setminus B$, respectively.
Thus, both $G[H\setminus A]$ and $G[H\setminus B]$ contain a cycle.

Consider a cycle in $G[H\setminus A]$.
Each vertex of $W$ has no neighbor in $C$ and at most
one neighbor in $B$.
Therefore, its degree in $G[H\setminus A]$ is at most one,
so the cycle avoids $W$.
As no edge joins $B$ to $C\setminus W$, the cycle lies
entirely in $B$ or entirely in $H\cap C$.
The latter is impossible because $G[H\cap C]$ is a forest, so $G[B]$ contains a cycle.
Similarly, $G[A]$ contains a cycle.

It follows that $|A|,|B|\geq 3$.
Since $A$ and $B$ are disjoint subsets of $H$,
we have $6\leq |H|\leq h$.
By condition (3), $s\geq |N_G(H)|\geq t-2$.
On the other hand, by Eq.\eqref{eq:budget}, we have $s\leq t-3$,
a contradiction.
\end{proof}


\begin{lemma}\label{lem:lower}
Let $k\geq 3$ and $n-k\geq 4$.
Then $\Sn$ is cyclic $\T$-diagnosable under both
the PMC and MM$^{*}$ models.
\end{lemma}

\begin{proof}
Recall that $\Sn$ is $(n-1)$-regular, and $n\geq 7$. Let $G=\Sn$.
We verify the three conditions of Lemma~\ref{lem:criterion}
with $r=n-1$, $h=7$, and $t=\T$.
Let $S\subseteq V(G)$ with $|S|\leq \T-1$.
By Lemma~\ref{lem:large}, $G-S$ has a component $L$
such that $|V(G)\setminus(S\cup L)|\leq 7$.
Since $3\leq k\leq n-4$, we have
$\T\leq 2n+2k-7\leq 4n-15$.
For $n\geq 7$,
\[
    |V(G)|=\frac{n!}{(n-k)!}
    \geq n(n-1)(n-2)>12n-39\geq 3\T+6.
\]
Thus, $|L|\geq |V(G)|-|S|-7\geq |V(G)|-\T-6>2\T$.
This verifies condition (1) of Lemma~\ref{lem:criterion}.

For condition (2) of Lemma~\ref{lem:criterion}, let $X\subseteq V(G)$ with $4\leq |X|\leq 7$.
If $G[X]$ is disconnected and contains a cycle,
then Lemma~\ref{lem:disconnected} yields
$|N(X)|\geq 2n+2k-7\geq \T$.
Finally, if $6\leq |X|\leq 7$, then
Lemma~\ref{lem:small}(1) yields
\[
    |N(X)|\geq n-k+1+(k-2)|X|
    \geq n+5k-11\geq \T-2.
\]
This verifies condition (3) of Lemma~\ref{lem:criterion}.
Verifying the three conditions, the result follows directly from Lemma~\ref{lem:criterion}.
\end{proof}

To summarize, combining Lemmas~\ref{lem:upper1}, ~\ref{lem:upper2}, and ~\ref{lem:lower}, we obtain Theorem~\ref{thm:main}.

\section{Concluding remarks}

In this paper, we determine the exact cyclic diagnosability of $(n,k)$-star graphs under the $\PMC$ and $\MM$ models for $k\geq 3$ and $n-k\geq 4$. In the same parameter range for $n$ and $k$, Shangguan et al.~\cite{Shangguan} established a lower bound of $n+3k-7$ and an upper bound of $2n+2k-7$. The analysis shows that when $n\leq 3k-2$, their upper bound $2n+2k-7$ is tight for the exact cyclic diagnosability, while their lower bound can be improved by $n-k$. On the other hand, when $n\geq 3k-1$, the exact cyclic diagnosability is $n+5k-9$, indicating that their lower bound can be raised by $2k-2$ and their upper bound can be reduced by $n-3k+2$.  

Recently, Guo et al.~\cite{Guo2026} independently established that for $n\geq 13$ and $5\leq k\leq\frac{n+2}{3}$, the cyclic diagnosability of $\Sn$ is $n+5k-9$. Specifically, when $n=13$ and $k=5$, the diagnosability is $n+5k-9=2n+2k-7=29$. In comparison with their findings, we extend the applicable range of $n$ from $n\geq 13$ to $n\geq 7$ and the range of $k$ from $k\leq\frac{n+2}{3}$ to $k\leq n-4$; notably, this includes smaller values of $k$, such as $k=3$ and $k=4$.

We also note that setting $k=3$ in Theorem~\ref{thm:main} yields $\ct_{\PMC}(S_{n,3})=\ct_{\MM}(S_{n,3})=n+6$ for $n\geq 7$. Therefore, further research could explore the cyclic diagnosability of $(n,k)$-star graphs for $k\leq 2$ or $n-k\leq 3$.

\section*{Acknowledgment}
This research is partially supported by the National Natural Science Foundation of China (Nos. 12471321, 12331013), Fundamental Research Funds for the Central Universities (No. KYAJBRC26004536) and Hebei Provincial Key Laboratory of Mathematical Theory and
Analysis for Network and Data Science.

\end{document}